\documentclass[11pt]{article}
\usepackage[a4paper,margin=27mm,top=25mm,bottom=25mm]{geometry}
\usepackage{amsmath,amssymb,amsthm}
\usepackage{enumitem,needspace}
\usepackage{tikz}
\DeclareMathOperator{\Mon}{Mon}
\usetikzlibrary{arrows.meta}
\usepackage[hidelinks]{hyperref}
\hypersetup{pdftitle={The Alon--Tarsi number of planar graphs without adjacent triangles}}
\newtheorem{conjecture}{Conjecture}
\newtheorem{theorem}{Theorem}
\newtheorem{definition}{Definition}
\newtheorem{observation}{Observation}
\newtheorem{corollary}[theorem]{Corollary}

\newtheorem{lemma}[theorem]{Lemma}

\DeclareMathOperator{\AT}{AT}
\DeclareMathOperator{\dist}{dist}
\setlist[enumerate]{leftmargin=2.3em,itemsep=3pt,topsep=5pt,label=(\roman*)}
\definecolor{ink}{RGB}{30,43,53}
\definecolor{ocean}{RGB}{0,103,147}
\definecolor{clay}{RGB}{183,66,24}
\definecolor{leaffill}{RGB}{215,237,232}
\definecolor{skyfill}{RGB}{225,240,249}
\definecolor{sandfill}{RGB}{255,233,199}
\tikzset{every picture/.style={line cap=round,line join=round},
  edge/.style={draw=ink,line width=.87pt},
  focus/.style={draw=ocean,line width=1.75pt},
  cut/.style={draw=clay,line width=1.28pt,dash pattern=on 3.1pt off 2pt},
  vertex/.style={circle,fill=ink,minimum size=5pt,inner sep=0pt},
  low/.style={vertex,draw=ink,fill=white,line width=1pt,minimum size=6.4pt},
  letter/.style={font=\small,inner sep=2.4pt,text=black},
  panel/.style={font=\small,inner sep=0pt,text=ink}}
\newcommand{\ptat}[3][vertex]{%
  \node[#1,label={[letter]#3:$#2$}] at (#2) {};}
\newcommand{\Tpoints}{%
  \foreach \n/\xx/\yy in {u/-1/0,v/1/0,x/0/-1.47,a/-2.84/0,b/-1/1.47,
      c/1/1.47,d/2.84/0,i/-2.06/-1.99,j/2.06/-1.99,k/0/-3.18,
      s/-.36/2.91,t/-2.66/2.17}
      {\coordinate (\n) at (\xx,\yy);}}
\newcommand{\Ttriangle}{%
  \fill[sandfill] (u)--(v)--(x)--cycle;
  \draw[edge] (u)--(v)--(x)--cycle;}
\newcommand{\Tleft}{%
  \fill[leaffill] (u)--(a)--(b)--cycle;
  \fill[skyfill] (u)--(b)--(c)--(v)--cycle;
  \draw[edge] (u)--(a)--(b)--(u) (b)--(c)--(v);}
\newcommand{\Tbottom}{%
  \fill[skyfill] (u)--(a)--(i)--(x)--cycle;
  \draw[edge] (a)--(i)--(x);}
\newcommand{\Tright}{%
  \fill[leaffill] (v)--(c)--(d)--cycle;
  \draw[edge] (v)--(d)--(c);}
\newcommand{\Tfull}{%
  \Tleft\Tbottom\Tright
  \fill[skyfill] (v)--(d)--(j)--(x)--cycle;
  \draw[edge] (v)--(d)--(j)--(x);
  \Ttriangle}
\newcommand{\Tnames}{%
  \ptat[low]{u}{211}\ptat[low]{v}{329}
  \foreach \n/\ang in {a/180,b/123,c/57,d/0,i/231,j/309}{\ptat{\n}{\ang}}}
\newcommand{\sidevertices}{%
  \ptat{a}{180}\ptat{b}{113}\ptat{c}{49}
  \ptat{s}{90}\ptat{t}{180}}
\newcommand{\Tlabels}{%
  \node[letter] at (0,-.50) {$T$};
  \node[letter] at (-1.59,.46) {$\Delta_u$};
  \node[letter] at (1.59,.46) {$\Delta_v$};}
\title{\vspace{-1.42em}The Alon--Tarsi number of planar graphs\\ without adjacent triangles}
\author{Chenglong Deng\thanks{Zhejiang Normal University, China. Email: chenglongdeng@zjnu.edu.cn} \and Xuding Zhu\thanks{Zhejiang Normal University, China. Partially supported by Grant:    NSFC 12371359.
Email: xdzhu@zjnu.edu.cn}}
\date{December 22, 2026}

\begin{document}
\maketitle
\vspace{-3.55em}

\begin{abstract}
The Alon--Tarsi number $\AT(G)$ of a graph $G$ is the least positive integer $k$ such that the graph polynomial of $G$ has a monomial with nonzero coefficient in which every exponent is less than $k$. We prove that $\AT(G)\le4$ for every planar graph $G$ without adjacent triangles. Consequently, every such graph is $4$-choosable, as conjectured by Wang and Lih, and is also $4$-paintable.
\end{abstract}

\section{Introduction}

All graphs in this paper are finite and simple, unless otherwise stated. A proper colouring of a graph $G$ with colour set $C$ is a mapping $\phi: V(G) \to C$ such that $\phi(u) \ne \phi(v)$ for each $uv \in E(G)$. We say $G$ is \emph{$k$-colourable} if $G$ admits a proper colouring using a set of $k$ colours. The \emph{chromatic number} of $G$ is $$\chi(G) = \min\{k: G \text{ is $k$-colourable}\}.$$

A \emph{list assignment} for $G$ is a mapping $L$ that assigns to each vertex $v$ of $G$ a set $L(v)$ of permissible colours. An $L$-colouring of $G$ is a proper colouring $\phi$ of $G$ such that $\phi(v) \in L(v)$ for each vertex $v$. 
Denote by $\mathbb N^G$ the set of mappings $f\colon V(G)\to\mathbb Z_{\ge 0}$. For $f \in \mathbb N^G$, an $f$-assignment is a list assignment $L$ with $|L(v) | \ge f(v)$  for each vertex $v$. 
We say $G$ is \emph{$f$-choosable} if $G$ admits an $L$-colouring for every $f$-assignment $L$. The \emph{choice number} of $G$ is 
$${\rm ch}(G) = \min\{k: G \text{ is $k$-choosable}\}.$$

An online version of list colouring of a graph is defined through a two-person game. For $f \in \mathbb N^G$, the \emph{ $f$-painting game} of $G$ is played by two players: Lister and Painter. Initially, each vertex $v$ has $f(v)$ tokens, and is uncoloured.  In each round, Lister selects a nonempty set $U$ of uncoloured vertices, and removes one token from each vertex $v \in U$. Painter chooses an independent set $I$ of $G$ contained in $U$ and colours vertices in $I$. 
At the end of a round, the game ends either if some uncoloured vertex has no token left, in which case Lister wins the game, or every vertex is coloured, in which case Painter wins the game. In particular, if some vertex initially has no token, Lister wins immediately. We say $G$ is \emph{$f$-paintable} if Painter has a winning strategy in this game. The \emph{ paint number} of $G$ is 
$$\chi_P(G) = \min\{k: G \text{ is $k$-paintable}\}.$$
Note that if $G$ is $f$-paintable, then $G$ is $f$-choosable: For an $f$-assignment $L$ of $G$, we may first trim the lists to size $f(v)$ at each vertex $v$. After relabelling colours by integers, we may assume that $\cup_{v \in V(G)} L(v) =\{1,2,\ldots, q\}$ for some positive integer $q$. In the $i$th round, Lister can choose the set $U = \{v: v \text{ is uncoloured and } i \in L(v)\}$ (skip the move if $U = \emptyset$). If Painter wins, then the resulting colouring of $G$ is an $L$-colouring of $G$. Therefore, for any graph $G$,
$$\chi(G) \le {\rm ch}(G) \le \chi_P(G).$$

The \emph{graph polynomial} of a graph $G$ is
$$
           P_G(\mathbf x)=\prod_{uv\in E(G)}(x_u-x_v).
$$
For each edge $uv$ of $G$, we choose either    $(x_u-x_v)$ or $(x_v-x_u)$. Different choices affect only the overall sign, which is irrelevant to our problem. So we choose either of the terms $(x_u-x_v)$ or $(x_v-x_u)$ for each edge $uv$ at our convenience.

Relabelling the colours by integers when necessary, a mapping $\phi: V(G) \to \mathbb N$  is a proper colouring of $G$ if and only if   $P_G(\phi) \ne 0$, where $P_G(\phi)$ is the evaluation of $P_G$ at $x_v = \phi(v)$. The Combinatorial Nullstellensatz \cite{Alon} gives a sufficient condition for the existence of a nonzero point of a multivariate polynomial on a given grid. 
For $t \in \mathbb N^G$, let
$$\mathbf{x}^t=\prod_{v\in V(G)}x_v^{t(v)}.$$
We denote by $[\mathbf{x}^t]P_G$ the coefficient of the monomial $\mathbf{x}^t$ in $P_G$ (when $P_G$ is written as a linear combination of monomials). 
We say $\mathbf{x}^t$ is a {\em non-vanishing monomial} of $P_G$ if $[\mathbf{x}^t]P_G \ne 0$. Let 
$${\rm Mon}(P_G) = \{\mathbf{x}^t: [\mathbf{x}^t]P_G \ne 0\}.$$

It follows from Combinatorial Nullstellensatz that if $ \mathbf{x}^t \in \Mon(P_G)$ and $L$ is a list assignment of $G$ with $|L(v)| > t(v)$ for each vertex $v$, then $P_G$ has a nonzero point $\mathbf{x}$ with $x_v \in L(v)$, which is a proper $L$-colouring of $G$.   

For $f \in \mathbb N^G$, we say $G$ is \emph{$f$-AT} if there exists $\mathbf{x}^t \in {\rm Mon}(P_G)$ such that $t(v) < f(v)$ for each vertex $v$. Such a monomial $\mathbf{x}^t$ is called a \emph{witness monomial} for $G$ to be $f$-AT. If $G$ is $f$-AT, then $G$ is $f$-choosable \cite{AT,Alon}. This result was strengthened by Schauz \cite{SchauzF,Schauz} who proved that if $G$ is $f$-AT, then $G$ is $f$-paintable.    The   \emph{Alon--Tarsi number} $\AT(G)$ of $G$ is defined as 
\[\AT(G)=\min\{k\ge1:G\text{ is }k\text{-AT}\}.\]
It follows from the discussion above that for any graph $G$,
$$\chi(G) \le {\rm ch}(G) \le \chi_P(G) \le \AT(G).$$

Another variation of the choice number of a graph is the DP-chromatic number $\chi_{DP}(G)$, introduced as correspondence colouring by Dvo\v{r}\'ak and Postle \cite{DP}, which has also been studied extensively. We shall not discuss this parameter other than mention that $\chi_{DP}(G)$ is an upper bound for ${\rm ch}(G)$, and that $\AT(G)$ need not be an upper bound for $\chi_{DP}(G)$ (for example, for even cycles).  

Motivated by the famous Four Colour Problem, colouring of planar graphs has been a central topic in chromatic graph theory. It was proved by Thomassen \cite{Thomassen} that every planar graph is $5$-choosable, and proved by Voigt \cite{Voigt} that there are planar graphs that are not $4$-choosable. Thomassen's result was strengthened   by Schauz \cite{SchauzF}, Dvo\v{r}\'ak and Postle \cite{DP}, and Zhu \cite{Zhu}, respectively, who showed that for any planar graph $G$, $\chi_P(G), \chi_{DP}(G), AT(G) \le 5$. 

Natural questions are which planar graphs are $4$-choosable (respectively,  $4$-paintable, DP-$4$-colourable, and $4$-AT), and which planar graphs are $3$-colourable (respectively, $3$-choosable, $3$-paintable, DP-$3$-colourable, and $3$-AT). These questions have been studied extensively in the literature. We refer to \cite{Borodin} for a comprehensive survey. 

In this paper, we focus on one conjecture, proposed by Wang and Lih \cite{WL}. We say two triangles in a graph are \emph{adjacent} if they share an edge and \emph{intersecting} if they share a vertex. It was proved in~\cite{WL} that every planar graph without intersecting triangles is $4$-choosable. They proposed the following conjecture.

\begin{conjecture}\label{conj:WL}
Every planar graph without adjacent triangles is $4$-choosable.
\end{conjecture}

This problem has been studied in a number of papers. Assume $G$ is a planar graph with no adjacent triangles. It was proved in the literature that $G$ is $4$-choosable if one of the following extra conditions is satisfied:
\begin{enumerate}
    \item No triangle is adjacent to a $4$-cycle (Borodin and Ivanova \cite{BI2008}; see also Cheng, Chen and Wang \cite{CCW}).
    \item No $4$-cycle has two consecutive edges that belong to triangles with distinct third vertices outside the $4$-cycle (Tian and Li \cite{TL2024}, Theorem~1.4, which in fact proves DP-$4$-colourability).
    \item There are no adjacent $4$-cycles and no small suns (Lin, Yang and Chang \cite{LYC}; see their definition in Section~2).
\end{enumerate}

Related results for DP-$4$-colourability have been obtained by Kim and Yu \cite{KY}, who forbid $4$-cycles adjacent to triangles, and by Liu and Li \cite{LL}, who forbid $4$-cycles adjacent to two triangles. Li and Wang \cite{LiWang} obtained further sufficient conditions, subsequently strengthened by Tian and Li \cite{TL2024}. Niu \cite{Niu} proved that $\AT(G)\le4$ if no triangle is adjacent to a $4$-cycle. However, Conjecture~\ref{conj:WL} remained largely open.

The following is the main result of this paper: 

\begin{theorem}\label{thm:main}
If $G$ is a planar graph without adjacent triangles, then $\AT(G)\le4$. Consequently, 
${\rm ch}(G) \le \chi_P(G) \le 4$. 
\end{theorem}

For the purpose of using induction, we prove a stronger, and more technical statement.

Let $G$ be a plane graph whose outer face is bounded by a cycle $R$. We call the vertices of $R$ \emph{roots} and the others \emph{interior vertices}. In this paper, $E(R)$ denotes the set of all edges of $G$ with both ends in $V(R)$, including chords.   The \emph{bound function} of $G$ is defined as 
$$
          f_R(v)=
          \begin{cases}
              1&\text{if }v\in V(R),\\
              4&\text{otherwise}.
          \end{cases}
$$

\begin{theorem}\label{thm:disc}
Let $G$ be a simple plane graph without adjacent triangles whose outer face is bounded by a cycle $R$ of length at most five. Then $G-E(R)$ is $f_R$-AT.
\end{theorem}

\begin{proof}[Proof of Theorem~\ref{thm:main} assuming Theorem~\ref{thm:disc}]
Draw $G$ inside a triangle $R$ disjoint from $G$. Apply Theorem~\ref{thm:disc} to $G\cup R$. Deleting the edges of $R$ leaves $G$ and three isolated vertices. So $P_G = P_{(G\cup R)-E(R)}$, and $G$ is $4$-AT.
\end{proof}

The remainder of this paper is devoted to the proof of Theorem \ref{thm:disc}. 

\section{An identification lemma for \texorpdfstring{\(f\)}{f}-AT graphs}\label{sec:poly}

Let $H$ be a finite loopless graph, possibly with parallel edges, and let
$\mathcal P=\mathbb Z[\mathbf{x}]$ be the polynomial ring with
indeterminates $\mathbf{x}=\{x_v:v\in V(H)\}$. Let
$f\colon V(H)\to\mathbb Z_{\ge0}$ be a bounding function (\(f(v)\) is called the bound of $v$),  and let
\[
   \mathcal I_f=\langle x_v^{f(v)}:v\in V(H)\rangle
\]
be the ideal of $\mathcal P$ generated by
$\{x_v^{f(v)}:v\in V(H)\}$.

\begin{observation}\label{obs:equiv}
For $P\in\mathcal P$, we have $P\in\mathcal I_f$ if and only if
for each $\mathbf{x}^t\in\Mon(P)$, there is a vertex $v\in V(H)$
such that $t(v)\ge f(v)$.
\end{observation}

\begin{proof}
If each monomial in $\Mon(P)$ is divisible by some $x_v^{f(v)}$,
then each of these monomials belongs to $\mathcal I_f$. Hence
$P\in\mathcal I_f$.

Conversely, if $P\in\mathcal I_f$, then
$P=\sum_{v\in V(H)}x_v^{f(v)}P_v$, where $P_v\in\mathcal P$.
Each $\mathbf{x}^t\in\Mon(P)$ occurs in at least one of the summands
$x_v^{f(v)}P_v$. For this vertex $v$, we have $t(v)\ge f(v)$.
\end{proof}

 Recall that $H$ is $f$-AT if and only if
there is a monomial $\mathbf{x}^t\in\Mon(P_H)$ such that $t(v)<f(v)$
for each $v\in V(H)$.

\begin{corollary}\label{cor:equiv}
$H$ is $f$-AT if and only if $P_H\ne 0$ in $\mathcal P/\mathcal I_f$.
\end{corollary}

\medskip
\noindent\textbf{Convention.}
Unless otherwise stated,  polynomial calculations in the remainder of this paper  
are carried out in the quotient ring $\mathcal P/\mathcal I_f$, where the graph $H$ and function $f$ will be clear from the context or specified explicitly. 
By a slight abuse of
notation, we use the same symbol for a polynomial and its residue
class. Thus $P=P'$ means that $P-P' \in\mathcal I_f$.

\medskip
For brevity, we write $v$ for $x_v$. By Observation~\ref{obs:equiv},
each residue class has a unique representative all of whose monomials have exponent less than $f(v)$ at every variable $v$ (if some $f(v)=0$, the quotient is the zero ring). We denote by $\tilde P$ the representative of the residue class containing the polynomial $P$. In other words, $\tilde{P}$ is obtained by deleting all monomials divisible by $v^{f(v)}$ for some vertex $v$. 
We write $[v^d]P$ for the
coefficient of $v^d$ in $\tilde{P}$. Note that the  coefficient $[v^d]P$ is a polynomial in the remaining variables, and if $d \ge f(v)$, then $[v^d]P=0$.

For two nonadjacent vertices $s,a$ of $H$, let $H/(s=a)$ be the graph
obtained from $H$ by identifying $s$ with $a$. The resulting vertex
keeps the name $a$ and the value $f(a)$. 
We retain all edges with their multiplicities. Note that
\[
                 P_{H/(s=a)}=P_H|_{s=a}.
\]
as an identity in the ordinary polynomial ring, with compatible signs for corresponding edge factors. Here $P|_{s=a}$ is
obtained from $P$ by replacing $s$ by $a$. If $f(a)\le f(s)$, this
substitution is well defined on residue classes, as $a^{f(s)}=0$.
For an edge $st$ of $H$, we obtain $H-st$ by deleting one copy of $st$.

\medskip
A useful tool in   inductive proofs of colourability of graphs is to identify non-adjacent vertices. If the resulting graph is colourable, then splitting the identified vertex back to the original vertices, we obtain a special colouring of the original graph. To explain this idea, we consider the following situation.

Let $H$ be a graph, 
$k\ge 3$, and $z$ be a vertex of degree $k$ with $k$ distinct
neighbours. Suppose that $s,t,a$ are distinct neighbours of $z$,
$st\in E(H)$ and $\min\{d_H(s),d_H(t)\}\le k$. Let $B=H-z-st$. From a $k$-colouring of   $B/(s=a)$  (or of $B/(t=a)$), we can deduce a $k$-colouring of $H$ as follows: By splitting the identified vertex $s=a$ back into two vertices $s$ and $a$, we obtain a $k$-colouring $\phi$
of $B$ in which $\phi(s)=\phi(a)$. If $\phi(s)\ne\phi(t)$, then $\phi$
is a $k$-colouring of $H-z$ and the neighbours of $z$ use at most
$k-1$ colours. Hence $\phi$ extends to a $k$-colouring of $H$.
  Assume that $\phi(s)=\phi(t)=c$. As one of $s,t$ has degree at most
$k-2$ in $B$, we can recolour that vertex with a colour different
from $c$ and unused by its neighbours in $B$. Now we have a colouring of $H-z$ (as $s$ and $t$ have
different colours), and the neighbours of $z$ still use at most
$k-1$ colours.  Again the colouring extends to a $k$-colouring of $H$.

In list colouring of a graph, we cannot identify two non-adjacent vertices, as they may have distinct lists. 

Surprisingly, we shall show in this section  that this particular process of identifying   two non-adjacent vertices works in the setting of $f$-AT. This is a key innovative tool in this paper, which might be uesful elsewhere.

For \(k\ge3\), let  
\[
          Q_k(s,a)=s^{k-1}+s^{k-2}a+\cdots+sa^{k-2}+a^{k-1}.
\]

\begin{lemma} \label{lem:eliminate}
Let \(z\) be a $k$-vertex of $H$ with $k$ distinct neighbours and with $f(z)=k$. Let \(s,t,a\) be distinct neighbours of \(z\) with
\(st\in E(H)\). Let \(B=H-z-st\). If \(L\) is a polynomial which does not involve \(z\)
and \(LP_H=0\), then
\[
            Q_k(s,a)LP_B=Q_k(t,a)LP_B .
\]
\end{lemma}
\begin{proof}
For $j\ge 0$, let
\[
  h_j=h_j(s,t,a)=\sum_{\substack{p,q,r\ge 0\\p+q+r=j}}s^pt^qa^r.
\]
In particular, $h_0=1$. Then
\begin{equation}\label{eq:diff}
 Q_k(s,a)-Q_k(t,a)
  =\sum_{r=0}^{k-2}a^r(s^{k-1-r}-t^{k-1-r})
  =(s-t)h_{k-2}.
\end{equation}

Let $W=N_H(z)$ and let $e_i$ be the $i$th elementary symmetric
polynomial in the variables in $W$, with $e_0=1$. Choosing the signs
of the edge factors appropriately, we have
\[
   0=LP_H=(t-s)LP_B\prod_{w\in W}(z-w).
\]
As $f(z)=k$, for $i=1,\ldots,k$ we have
\begin{equation}\label{eq:zcoeff}
   0=[z^{k-i}](LP_H)=(t-s)(-1)^ie_iLP_B.
\end{equation}

Write $W=\{s,t,a,y_1,\ldots,y_{k-3}\}$. To eliminate $y_1,\ldots,y_{k-3}$ from these equations, let $u$ be
an auxiliary indeterminate. As an identity of formal power series in $u$,
\[
 \left(\sum_{i=0}^{k}(-1)^ie_i u^i\right)
 \left(\sum_{j\ge 0}h_j u^j\right)
 =\frac{\prod_{w\in W}(1-wu)}{(1-su)(1-tu)(1-au)}
 =\prod_{\ell=1}^{k-3}(1-y_\ell u).
\]
Here the empty product is $1$ if $k=3$. As the right-hand side has
degree at most $k-3$ in $u$, comparing the coefficients of $u^{k-2}$
gives
\[
             h_{k-2}+\sum_{i=1}^{k-2}(-1)^ie_i h_{k-2-i}=0.
\]
Multiplying this equality by $(t-s)LP_B$ and applying
\eqref{eq:zcoeff}, we obtain
\[
       0=(s-t)h_{k-2}LP_B=\big(Q_k(s,a)-Q_k(t,a)\big)LP_B,
\]
where the last equality follows from \eqref{eq:diff}.
\end{proof}

\begin{lemma}\label{lem:identify}
Let $k\ge 3$. Assume that $d_H(z)=k$,
$N_H(z)=\{s,t,a,y_1,\ldots,y_{k-3}\}$ consists of $k$ distinct
vertices and $st\in E(H)$. 
Assume further that
\[
                f(z)=f(s)=f(t)=k \quad\text{and}\quad f(a)\le k.
\]
Let $B=H-z-st$. If $P_H=0$ and    $\min\{d_B(s),d_B(t)\}\le k-2$, then
\[
                  P_B|_{s=a}=0 \quad\text{and}\quad P_B|_{t=a}=0.
\]
In particular, $P_{B/(s=a)}=0$ and $P_{B/(t=a)}=0$ whenever the
respective identifications are defined.
\end{lemma}

\begin{figure}[htbp]
\centering
\begin{tikzpicture}[scale=.82,
  merged/.style={vertex,fill=ocean,minimum size=6.4pt},
  stub/.style={edge,draw=ink!65},
  arr/.style={-{Stealth[length=2.4mm]},draw=ink,line width=.83pt}]
\foreach \m/\X in {0/0,1/7.1,2/14.2}{
 \begin{scope}[xshift=\X cm]
 \coordinate (y) at (0,1.35);
 \coordinate (t) at (.9,-1.35);
 \coordinate (z) at (0,0);
 \coordinate (s) at (1.68,0);
 \coordinate (a) at (-1.68,0);
 \ifnum\m=0
   \fill[sandfill] (z)--(s)--(t)--cycle;
   \draw[edge] (y)--(z)--(t);
   \draw[focus] (a)--(z)--(s);
   \draw[cut] (s)--(t);
   \ptat[low]{z}{230}
 \fi
 \ifnum\m<2
   \draw[stub] (-2.22,.68)--(a)--(-2.22,-.68)
               (2.22,.68)--(s)--(2.22,-.68);
   \node[merged] at (a) {};
   \node[merged] at (s) {};
   \node[letter] at (-1.49,.45) {$a$};
   \node[letter] at (1.49,.45) {$s$};
 \else
   \draw[stub] (-1.19,.68)--(z)--(-1.19,-.68)
               (1.19,.68)--(z)--(1.19,-.68);
   \node[merged,label={[letter]90:$a$}] at (z) {};
 \fi
 \ptat{y}{0}\ptat{t}{0}
 \end{scope}}
\draw[arr] (2.55,0)--(4.55,0)
  node[panel,midway,above=5pt]{delete $z$, $st$};
\draw[arr] (9.6,0)--(12.45,0)
  node[panel,midway,above=5pt]{identify $s$ with $a$};
\node[panel] at (0,-2.08) {$H$};
\node[panel] at (7.1,-2.08) {$B=H-z-st$};
\node[panel] at (14.2,-2.08) {$B/(s=a)$};
\end{tikzpicture}
\caption{The case $k=4$, with $y=y_1$. Delete $z$ and the dashed
edge $st$, then identify $s$ with $a$. The short grey lines indicate
the remaining edges at $s$ and $a$.}\label{fig:local}
\end{figure}
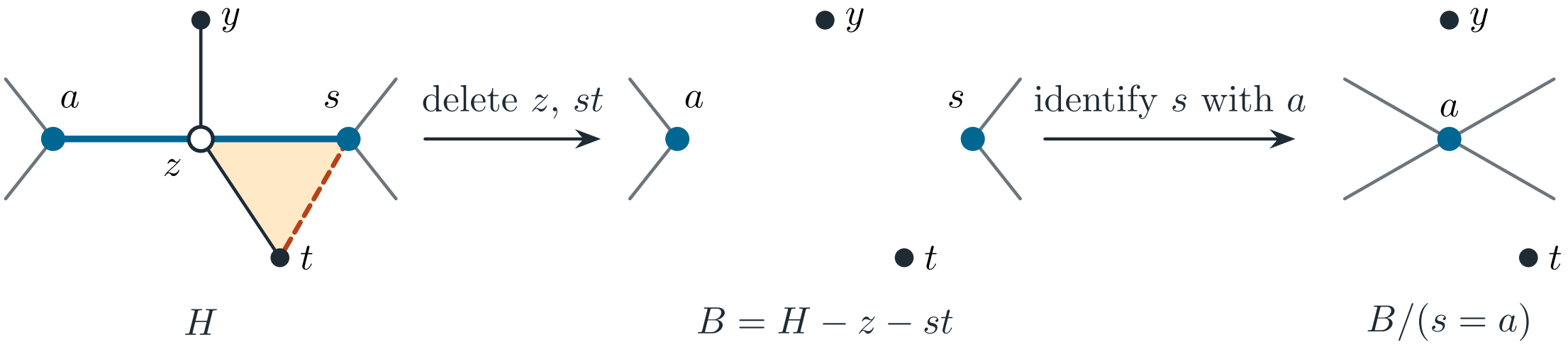

\begin{proof}
By symmetry, we may assume that $d_B(s)\le k-2$.
As $f(s)=k$ and $f(a)\le k$, we have
\[
       0=s^k-a^k=(s-a)Q_k(s,a).
\]
Hence $sQ_k(s,a)=aQ_k(s,a)$. It follows that for any polynomial $P$,
\begin{equation}\label{eq:equal}
              Q_k(s,a)P=Q_k(s,a)P|_{s=a}.
\end{equation}
Therefore,
\begin{equation}\label{eq:substitution2}
   [s^{k-1}]\big(Q_k(s,a)P\big)
   =[s^{k-1}]\big(Q_k(s,a)P|_{s=a}\big)=P|_{s=a}.
\end{equation}
The last equality holds because $P|_{s=a}$ does not contain $s$
and $[s^{k-1}]Q_k(s,a)=1$. Similarly,
\begin{equation}\label{eq:substitution2b}
             [t^{k-1}]\big(Q_k(t,a)P\big)=P|_{t=a}.
\end{equation}

Lemma~\ref{lem:eliminate}, applied with \(L=1\), gives
\(Q_k(s,a)P_B=Q_k(t,a)P_B\).

As $d_B(s)\le k-2$ and $Q_k(t,a)$ does not contain $s$,
it follows from \eqref{eq:substitution2} that
\[
  P_B|_{s=a}
  =[s^{k-1}]\big(Q_k(s,a)P_B\big)
  =[s^{k-1}]\big(Q_k(t,a)P_B\big)=0.
\]
Using the equality from Lemma~\ref{lem:eliminate} and \eqref{eq:equal},
\[
        Q_k(t,a)P_B=Q_k(s,a)P_B=Q_k(s,a)P_B|_{s=a}=0.
\]
Hence, by \eqref{eq:substitution2b},
\[
              P_B|_{t=a}=[t^{k-1}]\big(Q_k(t,a)P_B\big)=0.
\]
This completes the proof of Lemma~\ref{lem:identify}. 
\end{proof}

\medskip
\noindent\textbf{Remark.}
For $k=4$, writing $y=y_1$, the first two equations in
\eqref{eq:zcoeff} are
\[
 \begin{aligned}
  0&=[z^3]P_H=-(s+t+a+y)(t-s)P_B,\\
  0&=[z^2]P_H=\big(st+sa+ta+(s+t+a)y\big)(t-s)P_B.
 \end{aligned}
\]
Multiplying the first equation by $h_1=s+t+a$ and adding it to
the second gives
\[
  0=(s-t)(s^2+t^2+a^2+st+sa+ta)P_B
   =\big(Q_k(s,a)-Q_k(t,a)\big)P_B.
\]

\begin{theorem}\label{thm:identify}
Let $k\ge 3$ be an integer and let $f\colon V(H)\to\mathbb Z_{\ge0}$.
Let $z$ be a vertex of degree $k$ with $k$ distinct neighbours, and
let $s,t,a$ be distinct neighbours of $z$ such that $st\in E(H)$. Let $B=H-z-st$. Assume that
\[
                 f(z)=f(s)=f(t)=k \quad\text{and}\quad f(a)\le k,
\]
  and
$\min\{d_B(s),d_B(t)\}\le k-2$. If for some $v\in\{s,t\}$, $v$ and $a$ are
nonadjacent in $B$ and $B/(v=a)$ is $f$-AT, then $H$ is $f$-AT.
Here the identified vertex retains the bound  $f(a)$.
\end{theorem}
\begin{proof}
If $H$ is not $f$-AT, then $P_H=0$ by Corollary~\ref{cor:equiv}.
By Lemma~\ref{lem:identify}, $P_{B/(v=a)}=P_B|_{v=a}=0$, contrary
to the assumption that $B/(v=a)$ is $f$-AT.
\end{proof}

\begin{lemma} \label{lem:transfer}
Suppose \(W \in \mathbb Z[ {\bf x}] \), \(f(s)=f(t)=k\), \(f(a)\le k\), and \(Q_k(s,a)W=Q_k(t,a)W\).
If \([s^{k-1}]W=0\) or \([t^{k-1}]W=0\), then
\(W|_{s=a}=W|_{t=a}=0\).
\end{lemma}
\begin{proof}
By symmetry, assume \([s^{k-1}]W=0\).
By  \eqref{eq:substitution2}, 
\[
W|_{s=a}=[s^{k-1}](Q_k(s,a)W)=[s^{k-1}](Q_k(t,a)W)=0.
\]
By \eqref{eq:equal},
\[
Q_k(t,a)W=Q_k(s,a)W=Q_k(s,a)W|_{s=a}=0.
\]
Hence, by \eqref{eq:substitution2b},
\(W|_{t=a}=[t^{k-1}](Q_k(t,a)W)=0\).
\end{proof}

The applications of Lemmas \ref{lem:eliminate}, \ref{lem:identify}, \ref{lem:transfer} will be for the case $k=4$. We shall write $Q(s,a)$ for $Q_4(s,a)$.

\section{Structure of a minimum counterexample}\label{sec:proof}

Suppose Theorem~\ref{thm:disc} fails, and choose a counterexample \(G\) that minimizes first the number
of interior vertices and, subject to that, the length of \(R\).
Thus \(P_{G-E(R)}=0\) in the quotient ring with bounds \(f_R\).
All polynomial equalities in this section are in the corresponding
quotient ring, with inherited bounds after vertex deletions and
identifications.

We may assume that $R$ is chordless, since deleting its chords does not change $G-E(R)$.
We may also assume that \(G\) is connected. Otherwise
join components by bridges drawn in common faces inside $R$. This
preserves the class and each new edge only multiplies the zero polynomial
by another factor. We may assume that there is at least one interior vertex, since
otherwise \(P_{G-E(R)}=1\).

\begin{observation}
    \label{obs:smalldegree}
Let $d=d_H(v)<f(v)$, where degrees count multiplicities. Taking the coefficient of $v^d$ gives $[v^d]P_H=\pm P_{H-v}$ in the inherited quotient ring. Conversely, if $P_{H-v}=0$ in that ring, then $P_H=0$, since $P_H$ is the product of $P_{H-v}$ and the factors on the edges incident with $v$. Thus $P_H=0$ if and only if $P_{H-v}=0$.
\end{observation}

By Observation~\ref{obs:smalldegree} and minimality, each interior vertex has degree at least four. An interior $4$-vertex $v$ is called  \emph{low}, and an interior $5^+$-vertex is called   \emph{high}. A triangle is
\emph{internal} if all three vertices are interior. For a cycle $C$ in a plane graph $H$, ${\rm int}(C)$ and ${\rm ext}(C)$ denote the set of vertices contained in the interior and exterior of $C$, respectively. For $u,v \in C$, $C[u,v]$ denotes the segment of $C$ from $u$ to $v$ along the clockwise direction.  We call a path of length at most $3$ a \emph{short path}.

\begin{lemma}\label{lem:short}
If \(C\ne R\) is a cycle of length at most five, then ${\rm int}(C) = \emptyset$.  In particular, every triangle and every \(4\)-cycle
distinct from \(R\) bounds a bounded face.
A $5$-cycle distinct from $R$ has at most one chord.
\end{lemma}
\begin{proof}
Suppose $C$ is a cycle of length at most $5$ and ${\rm int}(C) =U \ne \emptyset$.
Let \(G_1\) be the graph drawn in the closed disk bounded by $C$, with root $C$, and let \(G_2=G-U\) have root \(R\).
No root of $G$ is strictly inside $C$. Since $R$ is chordless and $C\ne R$, $C$ contains an interior vertex of $G$. Both $G_1$ and $G_2$ have strictly fewer interior vertices than $G$.  Hence
  \(G_1 - E(C)\) is \(f_C\)-AT and \(G_2 - E(R)\) is \(f_R\)-AT.
Every edge with both ends on \(C\) is assigned to $G_2$, so in the ordinary polynomial ring (before passing to the quotient rings),
\[P_{G -E(R)}=\pm P_{G_1 -E(C) }P_{G_2 - E(R)}.\] A witness monomial \(x_U^\alpha\)
of \(P_{G_1- E(C)}\) (for $G_1 - E(C)$ to be $f_C$-AT) uses no boundary variable. Since its total degree
is \(|E(G_1 -E(C))|\), \([x_U^\alpha] P_{G_1 -E(C)}\) is a nonzero scalar \(\lambda\) even in the ordinary polynomial ring before setting the boundary variables to zero. As $P_{G_2 -E(R)}$ has no variable   in \(U\), we conclude that
\[
          [x_U^\alpha]P_{G - E(R)}=\pm\lambda P_{G_2 -E(R)}.
\]
Let $x^\beta$ be a witness monomial of $P_{G_2 -E(R)}$ (for $G_2 - E(R)$ to be $f_R$-AT). Then \(x_U^\alpha x^\beta\) is a non-vanishing monomial of $P_{G - E(R)}$, which is a witness for $G-E(R)$ to be $f_R$-AT,    a contradiction. 

As a \(4\)-cycle in $G$ has no chord (a chord would belong to two triangles), every triangle and $4$-cycle distinct from $R$ is facial. Any two chords of a $5$-cycle would also produce adjacent triangles, so such a cycle has at most one chord.  
\end{proof}
\begin{lemma}\label{lem:root}
If $|V(R)|=5$, then $d_G(w)\ge3$ for every root $w$.
\end{lemma}

\begin{proof}
Suppose $|V(R)|=5$. We first show that no interior vertex has two nonconsecutive neighbours on $R$. Indeed, if $z$ has two such neighbours, the path through $z$ between them divides the disc into two discs bounded by cycles of lengths four and five. By Lemma~\ref{lem:short}, $z$ is the only interior vertex. Since $d_G(z)\ge4$, it is adjacent to three consecutive roots, giving two adjacent triangles.

Now suppose that a root $w$ has degree two, with neighbours $w_1,w_2$. Let $G'=G-w+w_1w_2$, with root $R'$ obtained by replacing $w_1ww_2$ in $R$ with $w_1w_2$. As $w_1,w_2$ are nonadjacent and have no common neighbour in $G-w$, the new edge $w_1w_2$ is not contained in any triangle. As $P_{G'-E(R')} = P_{G-E(R)}$, this contradicts the minimality of $G$.
\end{proof}

Two neighbours of an interior vertex $w$ are \emph{nonconsecutive} if each interval in the cyclic order of neighbours of $w$ contains another neighbour of $w$.
In the reductions
below a vertex is identified with another along a path whose internal
vertices are deleted. To obtain a plane drawing, temporarily retain the edges of the path, delete all other edges incident with its internal vertices and then contract the path. We also delete all other edges specified in the reduction. We use
the following test for admissibility. Identifying nonadjacent vertices
can create a parallel pair only when they had a common neighbor, and a
new triangle whose two edges at the identified vertex come from
different original ends gives a length-three path between those ends.
If there are no parallel edges and no such mixed triangle, every
triangle lifts to an old triangle and no edge can be newly shared by
two triangles. Thus a pair with no path of length at most three can
safely be identified in this respect. For more vertices identified to
one vertex the same test applies to each pair. For two separate
identifications we also check that there is no edge between the two
classes, which rules out triangles involving both merged vertices.

\begin{observation}\label{obs:shortpath}
Let \(w\) be an interior vertex and let \(A,C\) be two nonconsecutive
neighbours in its cyclic order. Any short \(A\)--\(C\) path in \(G-w\)
has length three. Exactly one of its internal vertices is a neighbor
of \(w\); this vertex is the only neighbour in one of the two rotation
intervals between \(A\) and \(C\). In particular, one of the end edges
of the path is the edge opposite \(w\) in a triangle through \(w\).
\end{observation}
\begin{proof}
The path and the edges \(Aw,Cw\) form a cycle of length at most five,
different from \(R\). If neither interval had all its vertices on the
path, a neighbour of \(w\) would lie on each side, contrary to
Lemma~\ref{lem:short}. Both intervals are nonempty. A path of length two
through another neighbour of \(w\) would give two triangles sharing the
edge to that neighbour. A path of length three with both internal
vertices adjacent to \(w\) would likewise give two triangles sharing
an edge. The only possibility is as stated.
\end{proof}

\begin{lemma}\label{lem:rotation}
Let \(A,M,C\) be three consecutive neighbours of an interior vertex \(w\)
in this order, and suppose \(AM\notin E(G)\).
\begin{enumerate}
\item If \(MC\notin E(G)\) and \(w\) is high, there is no short
\(A\)--\(C\) path in \(G-w\).
\item If \(MC\in E(G)\) and there is a short \(A\)--\(C\) path in
\(G-w\) avoiding \(MC\), then \(w\) is low and \(wA\) lies in a triangle.
\end{enumerate}
\end{lemma}
\begin{proof}
In either case the path cannot use \(M\) as the singleton neighbor
of Observation~\ref{obs:shortpath}, since it would need one of \(AM,MC\) as a
path edge. The other rotation interval must therefore be a singleton
and \(d(w)=4\). In (ii) the triangle forced by the end edge of the
path must use \(wA\), since \(wC\) already lies in \(wMC\).
\end{proof}

An internal triangle $T=uvx$ is called {\em weak} if at least two vertices of $T$ are 4-vertices.

\begin{figure}[htbp]
\centering
\begin{tikzpicture}[scale=1.045]
\foreach \shift in {0,6.35}{
 \begin{scope}[xshift=\shift cm]
 \Tpoints\Tleft\Tbottom\Ttriangle
 \draw[white,line width=2.5pt] (v)--(x);
 \draw[cut] (v)--(x);
 \ifdim\shift pt=0pt
   \draw[focus] (a)--(b)--(c)--(v);
   \node[panel] at (-.92,-2.79) {(a) Identify $a$ with $v$};
 \else
   \draw[focus] (b)--(a)--(i)--(x);
   \node[panel] at (-.92,-2.79) {(b) Identify $b$ with $x$};
 \fi
 \ptat[low]{u}{211}\ptat{v}{0}\ptat{x}{311}
 \ptat{a}{180}\ptat{b}{123}\ptat{c}{57}\ptat{i}{240}
 \node[letter] at (0,-.45) {$T$};
 \end{scope}}
\end{tikzpicture}
\caption{The two paths forced by Lemma~\ref{lem:three}. After deleting $u$ and the dashed edge $vx$, the heavy path is the only short path between the indicated vertices. Here and below, open circles mark specified low vertices. A solid dot imposes no degree condition.}\label{fig:u}
\end{figure}
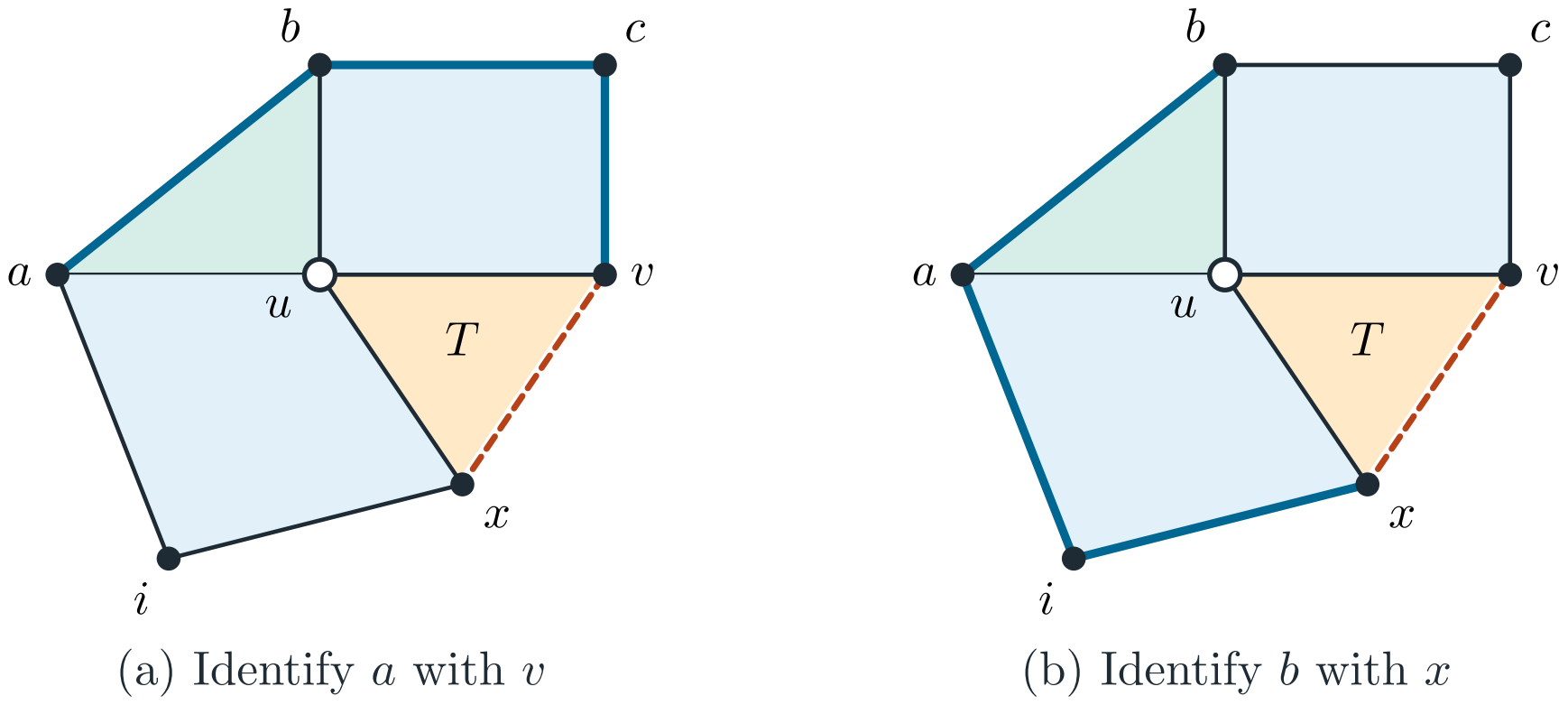

\begin{lemma}\label{lem:three}
Let \(T=uvx\) be a weak internal triangle and $u$ be a 4-vertex, with $N_G(u)= \{v,x,a,b\}$ occurring in this cyclic order.
Then the four faces incident to $u$ are as depicted in Figure~\ref{fig:u}. Moreover, each of $a,b$ is either a root or a $5^+$-vertex, and, in $J=G-u-vx$, the paths $a-b-c-v$ and $b-a-i-x$ are the unique short paths from $a$ to $v$ and from $b$ to $x$, respectively. 
\end{lemma}

\begin{proof} 
Let \(J=G-u-xv\). No vertex in \(\{a,b\}\) is adjacent to a vertex in \(\{v,x\}\), since
that would create a triangle sharing an edge with \(T\).
Apply Lemma~\ref{lem:identify} to \(H=G-E(R)\) at $u$ with the edge $vx$. The vertices $v,x$ have bound four, at least one has degree four, and each target $a,b$ has bound at most four. We conclude that  \(P_{(J-E(R))/(v=a)}=P_{(J-E(R))/(x=b)} =0\).

First we show that there is a short \(a\)--\(v\) path in \(J\). 
If \(a\) is a root
and \(v\) has a root neighbour \(q\) in \(J\), then \(q\ne a\), and
a shortest \(a\)--\(q\) subpath of \(R\) (which has length at most 2) followed by \(qv\) is a short
\(a\)--\(v\) path in \(J\). 

Assume \(a\) is not a root or \(v\) has no root neighbour in \(J\).  Then $R$ is the root of $J/(v=a)$ and  \[ (J-E(R))/(v=a)=(J/(v=a)) -E(R). \]  
 The fold along $v-u-a$ leaves $R$ intact. By minimality of $G$, $J/(v=a)$ contains adjacent triangles or parallel edges. By the admissibility test above, there is a parallel pair or a newly created mixed triangle at the identified vertex $v=a$.
Hence there is a short
\(a\)--\(v\) path in \(J\). 

By symmetry, there is a short \(b\)--\(x\) path.

By Observation~\ref{obs:shortpath}, the short path from \(a\) to \(v\) contains \(b\) or
\(x\) as an interior vertex. It is not \(x\) as \(vx\) was deleted and \(ax\) is absent. Since
\(bv\) is also absent, the path has the form \(a-b-c-v\).
Consequently \(uab\) is a triangle, and the chordless \(4\)-cycle
\(ubcv\) is facial. Its fixed facial sector from $ub$ to $uv$ determines $c$ uniquely. By symmetry the other path has the form
\(b-a-i-x\), and \(uaix\) bounds a face. If \(i=c\), the triangles
\(uab\) and \(abc\) share \(ab\); hence \(i\ne c\).

If \(b\) is an interior $4$-vertex in $G$, the rim-arc alternative in the $a$--$v$ argument is impossible, because the unique short $a$--$v$ path uses the interior vertex $b$ as its first vertex after $a$. Thus the equality between the folded graph with root edges deleted and the fold of $J-E(R)$ holds. Now $b$ is a $3$-vertex in $(J/(v=a))-E(R)$. By Observation~\ref{obs:smalldegree}, vanishing survives deleting $b$. The unique short $a$--$v$ path in $J$ is destroyed by deleting $b$. Hence $(J-b)/(a=v)$ contains no parallel pair and no new triangle, and is a smaller counterexample, a contradiction. Thus $b$ is either a root or a $5^+$-vertex. By symmetry, the same holds for $a$.
\end{proof}

Write  $\Delta_u=uab$ for the other triangle  at $u$. Its only low vertex is $u$. Thus we have the following observation.

\begin{observation}
    \label{obs:weaktriangle}
    If an interior $4$-vertex $u$ is incident to a weak triangle $T$, then it is incident to a non-weak triangle $T'$.
\end{observation}

We call $T'$ the companion triangle of $T$ at $u$, and denote it by $\Delta_u$. It is unique, since the triangles at a $4$-vertex use disjoint pairs of incident edges.

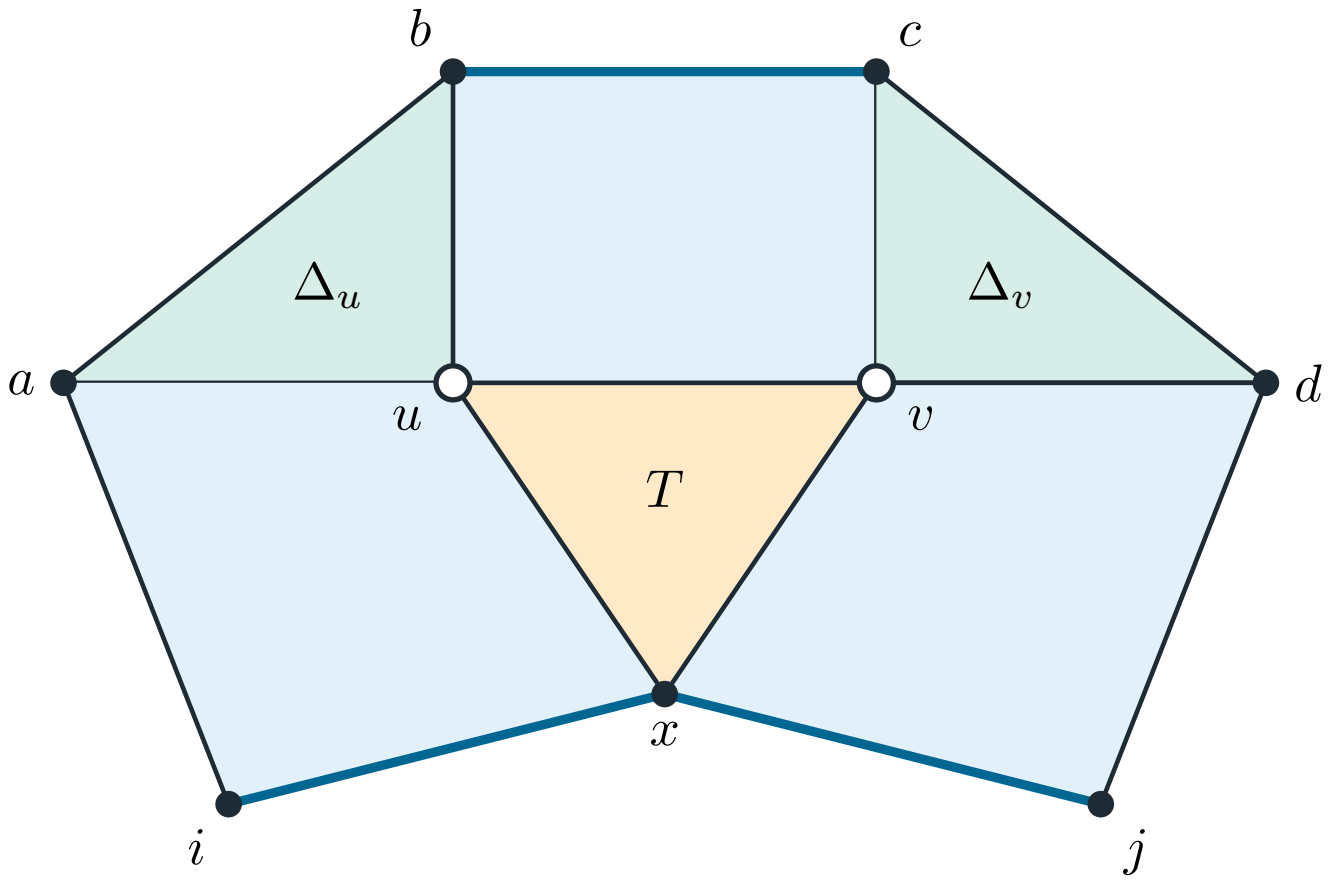
\begin{figure}[htbp]
\centering
\begin{tikzpicture}[scale=1.4]
\Tpoints\Tfull
\draw[focus] (b)--(c) (i)--(x)--(j);
\Tnames\ptat{x}{270}\Tlabels
\end{tikzpicture}
\caption{The three $4$-faces at $T$ when $u,v$ are low. The edge $bc$ is opposite $uv$. The edges $xi$ and $xj$ lie on either side of $T$ at $x$.}\label{fig:three}
\end{figure}

If $u,v$ are both low, apply Lemma~\ref{lem:three} also at $v$. The face across $uv$ is already determined. We obtain the companion triangle $\Delta_v$ at $v$ and the faces indicated in Figure~\ref{fig:three}. The vertices $a,b,c,d$ are high or roots. They are distinct, since $x$ is the only common neighbour of $u,v$. None is adjacent to $x$, since $xu,xv$ already belong to $T$.

The three faces at $x$ show that  $i,u,v,j$ are  consecutive neighbours of $x$ in this cyclic order.  As $d_G(x) \ge 4$,  $i \ne j$ (otherwise the three faces exhaust the rotation at $x$). When $x$ is low, then $T$ has a companion triangle $\Delta_x=xij$ at $x$. 

\subsection{Configurations at the companion triangles}

\begin{definition}
    \label{def-rho}
    For a high vertex or root \(w\), let \(\tau(w)\) be the number of  internal
triangles incident to $w$. In particular, \(\tau(w)=0\) for a root vertex $w$.
Let
\[
 \rho(w)=
 \begin{cases}
 0,& d_G(w)=5\text{ and }w\text{ is on two internal triangles, each with a low vertex},\\
 2,& \tau(w)\le d_G(w)-4,\\
 1,& \text{otherwise}.
 \end{cases}
\]
\end{definition}

Consider a weak triangle $T=uvx$ and one of its companion triangles
$\Delta_u$ at $u$ as indicated in Figure~\ref{fig:u}. We allow either \(v\) or \(x\) to be high, but not both.

\Needspace{9\baselineskip}
\begin{lemma}\label{lem:side}
Suppose $\rho(b)=0$. Then $vc$ lies in a triangle. If $bc$ also lies in a triangle, then $c$ is an interior $4$-vertex.
\end{lemma}

\begin{proof}
Since $\rho(b)=0$, the triangle $uab$ is internal. As in Lemma~\ref{lem:three}, identify $a,v$ in $J=G-u-vx$ and call the new vertex $m$. Both $a$ and $b$ are interior. By Lemma~\ref{lem:identify}, $H_1=(J-E(R))/(v=a)$ satisfies $P_{H_1}=0$.

Since $abcv$ is the unique short path from $a$ to $v$, the identification creates just one triangle $mbc$ and no parallel edges. By minimality, in the folded plane graph with the root edges restored, $mbc$ must share an edge with another triangle. This edge cannot be $mb$, since $bv$ is absent and $ab$ has lost its only triangle $uab$. Thus $vc$ or $bc$ lies in a triangle of $G$ (and $ac$ is absent, since otherwise $abc$ would share $ab$ with $abu$). If $bc$ lies in no triangle, we are done.

Suppose $bcs$ is a triangle. Since $\rho(b)=0$, both $c,s$ are interior and at least one is low. We use $bcs$ to delete $b$ and identify $s$ with $m$ as in Figure~\ref{fig:triple}. This gives the graph
$$
        H_2=(H_1-b-cs)/(s=m)
           =(G-E(R)-\{u,b\}-vx-cs)/(a=v=s) .
$$

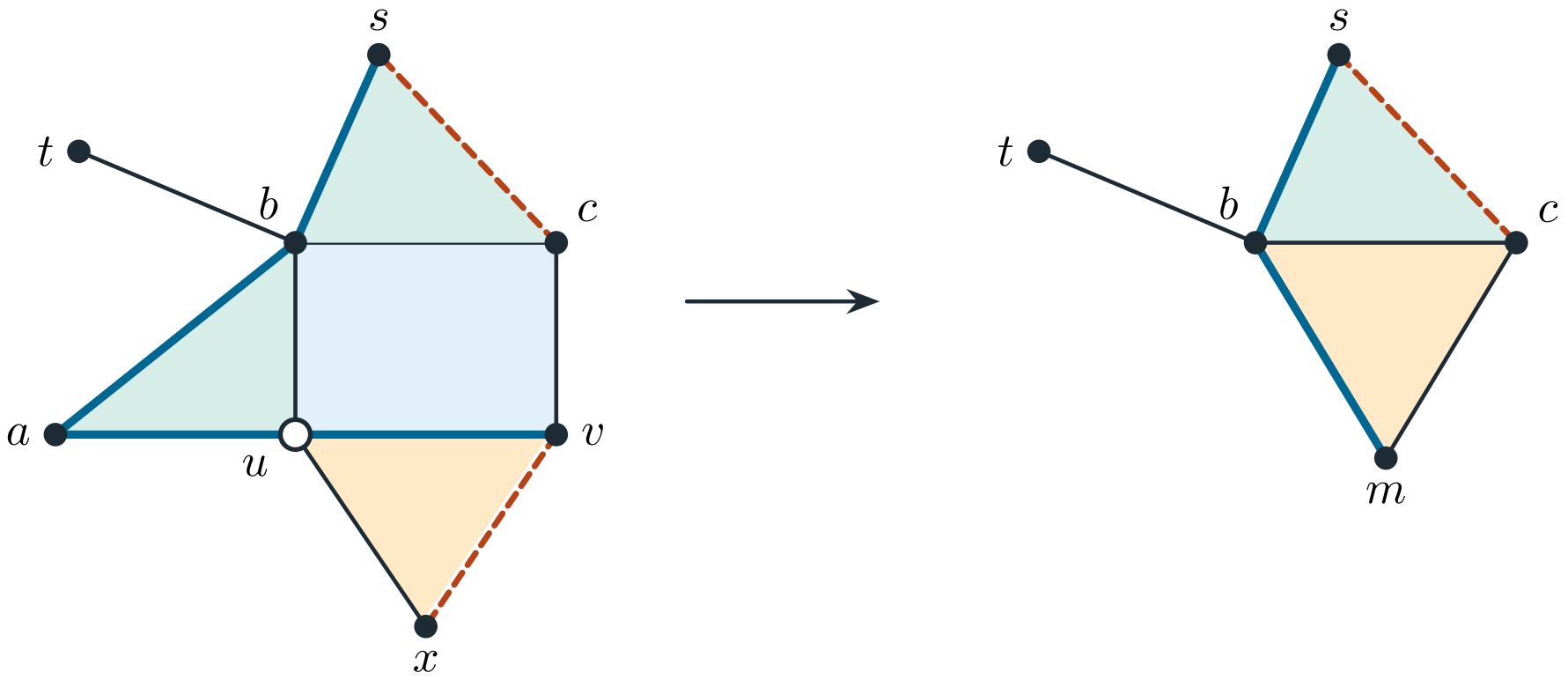
\begin{figure}[htbp]
\centering
\begin{tikzpicture}[scale=.98]
\Tpoints
\Tleft\Ttriangle
\fill[leaffill] (b)--(c)--(s)--cycle;
\draw[edge] (t)--(b)--(s);
\draw[focus] (v)--(u)--(a)--(b)--(s);
\draw[white,line width=2.5pt] (v)--(x);
\draw[cut] (v)--(x) (c)--(s);
\sidevertices\ptat[low]{u}{211}\ptat{v}{0}\ptat{x}{270}
\node[panel] at (-.94,-2.35) {(a) The paths $vua$ and $abs$ in $G$};
\begin{scope}[xshift=7.36cm]
\Tpoints
\coordinate (m) at (0,-.18);
\fill[sandfill] (m)--(b)--(c)--cycle;
\fill[leaffill] (s)--(b)--(c)--cycle;
\draw[edge] (b)--(c)--(m)--(b)--(s) (b)--(t);
\draw[cut] (s)--(c);
\draw[focus] (m)--(b)--(s);
\ptat{b}{113}\ptat{t}{180}\ptat{c}{44}\ptat{s}{90}\ptat{m}{270}
\node[panel] at (-.80,-2.35) {(b) The new triangle $mbc$ in $H_1$};
\end{scope}
\draw[ink,-{Stealth[length=2.5mm]},line width=.85pt] (2,1.02)--(3.48,1.02);
\end{tikzpicture}
\caption{The two identifications in Lemma~\ref{lem:side}. The path $vuabs$ in (a) joins the three vertices merged in $H_2$. In (b) only $a,v$ have been merged, giving $m$.}\label{fig:triple}
\end{figure}

We use Lemma~\ref{lem:identify} again. The intermediate graph $H_1$ need not be free of adjacent triangles, since the lemma is purely algebraic. The faces $abu,ubcv,bcs$ give the cyclic order $a,u,c,s,t$ at $b$ in $G$. As $bv,bx$ are absent, $b$ has four distinct neighbours $m,c,s,t$ in $H_1$. Also $ms$ is absent, since $as$ would give a second triangle on $ab$, and $vs$ a second triangle on $cs$.

Neither $c$ nor $s$ is among the four neighbours $v,x,a,b$ of $u$, so neither lost an edge when we deleted $u$ and $vx$. Identifying $a,v$ preserves the degrees of $c,s$, counting multiplicity. Hence
$$
           \min\{d_{H_1-b-cs}(s),d_{H_1-b-cs}(c)\}
                    =\min\{d(s),d(c)\}-2=2 .
$$
The bounds of $b,c,s,m$ are all four. Applying Lemma~\ref{lem:identify} at $b$ with the edge $sc$ gives $P_{H_2}=0$.

Now put $J'=G-\{u,b\}-vx-cs$. The path $vuabs$ meets $J'$ precisely in $v,a,s$, so we can identify these three interior vertices in the plane. By minimality, some two of them must be joined by a short path in $J'$. Otherwise the resulting graph would be simple, have no adjacent triangles and give $H_2$ upon deletion of $E(R)$.

Deleting $b$ destroys the only short path from $a$ to $v$. There is no short path from $a$ to $s$ either. Indeed, $a,t,s$ are consecutive at the high vertex $b$, and $at,ts$ are absent since $ab,bs$ already lie in $abu,bcs$, respectively. Thus Lemma~\ref{lem:rotation}(i) applies at $b$.

Hence a short path from $v$ to $s$ remains. The faces $ubcv,bcs$ make $v,b,s$ consecutive at $c$, with $vb$ absent and $bs$ present in $G$. The path avoids both deleted edges $cs,bs$. It also avoids $c$: otherwise it would have the form $v-c-q-s$, where $q\ne b$, so that $cqs$ and $bcs$ would share $cs$ in $G$. Lemma~\ref{lem:rotation}(ii) at $c$ now shows that $c$ is low and $vc$ lies in a triangle.
\end{proof}

We now assume that both $u$ and $v$ are low as in Figure~\ref{fig:three}. In particular $c$ is high or a root.

\begin{lemma}\label{lem:opposite}
If $\rho(b)=0$, then $\rho(c)=2$.
\end{lemma}

\begin{proof}
Suppose $\rho(b)=0$. Since $c$ is not low, Lemma~\ref{lem:side} shows that $bc$ lies in no triangle. If $c$ is a root, it has two interior neighbours $b,v$, so $d(c)\ge4$ and $\rho(c)=2$. Otherwise $c$ is high, and
$$
                       2\tau(c)\le d_G(c)-1
$$
since $bc$ is in no triangle. 

If $d_G(c)=6$, then $\tau(c)\le2$, and if $d_G(c)\ge7$, then $(d(c)-1)/2\le d(c)-4$. In either case $\rho(c)=2$. 

The only case left to exclude is
$$
                            d_G(c)=5,\qquad\tau(c)=2 .
$$
Suppose this occurs. All edges at $c$ except $bc$ are used by the two internal triangles. Thus $vcd$ is internal. The neighbours of  $b$ are $a,u,c,s,t$ in this cyclic order, where $s,t$ are the two remaining neighbours. Since $bc$ lies in no triangle, the second triangle at $b$ is $bst$. As $\rho(b)=0$,  $bst$ is internal and at least one of $s,t$ is low.

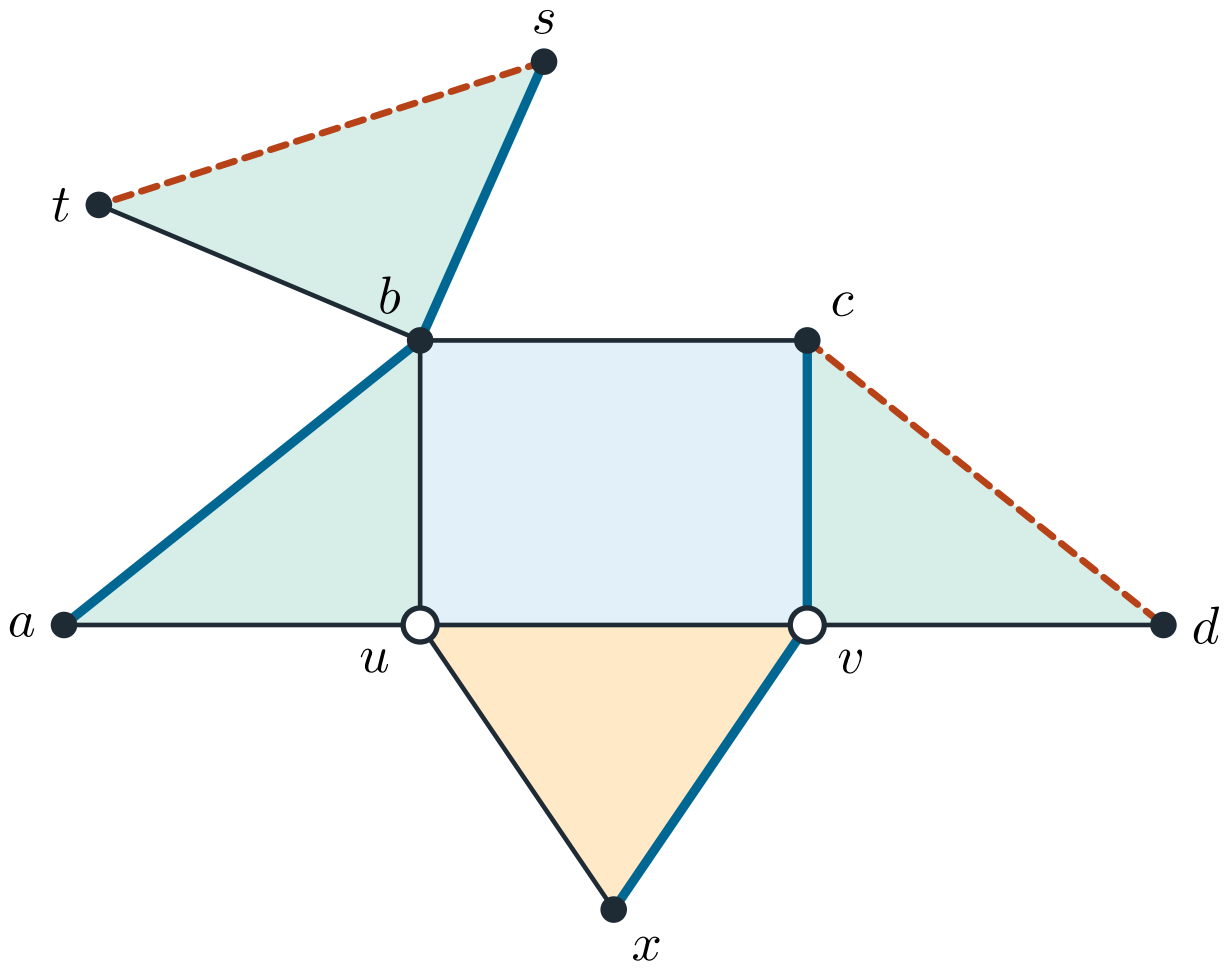
\begin{figure}[htbp]
\centering
\begin{tikzpicture}[scale=1.28]
\Tpoints
\fill[leaffill] (b)--(s)--(t)--cycle;
\fill[leaffill] (a)--(u)--(b)--cycle;
\fill[skyfill] (b)--(u)--(v)--(c)--cycle;
\fill[leaffill] (v)--(c)--(d)--cycle;
\fill[sandfill] (u)--(v)--(x)--cycle;
\draw[edge] (t)--(b)--(u)--(x) (b)--(c) (a)--(u)--(v)--(d);
\draw[cut] (s)--(t) (c)--(d);
\draw[focus] (a)--(b)--(s) (x)--(v)--(c);
\sidevertices\ptat[low]{u}{212}\ptat[low]{v}{325}\ptat{d}{0}\ptat{x}{286}
\end{tikzpicture}
\caption{In Lemma~\ref{lem:opposite} we delete $v$ and $cd$ first. We postpone identifying $c$ with $x$ along $cvx$ until we have deleted $u,b$ and $st$ and identified $s$ with $a$ along $sba$.}\label{fig:pair}
\end{figure}

We want to identify $c$ with $x$ along $cvx$. Deleting $v$ and $cd$ leaves $c$ of degree three and $d$ of degree at least three, so Lemma~\ref{lem:identify} need not apply at this stage. Deleting $b$ would remove $bc$ and bring the degree of $c$ down to two. But $b$ has degree five until we delete $u$, and $u$ has degree four until we delete $v$.

We therefore eliminate $v$ by Lemma~\ref{lem:eliminate} and keep the resulting equality while deleting $u$ and $b$. Only then will we apply Lemma~\ref{lem:transfer} to identify $c$ with $x$.

All nine vertices in Figure~\ref{fig:pair} are distinct and are nonroots. Indeed, $u,v,x$ are interior by hypothesis, $a,b,s,t$ are interior since $\rho(b)=0$, and $c,d$ are interior since $vcd$ is internal. The vertices $s,t$ differ from $u,a,c$ by their choice at $b$, from $v,d$ because $bc$ lies in no triangle, and from $x$ because $bx$ is absent. Also $as$ and $cx$ are absent since $ab$ and $xv$ already lie in $abu$ and $xuv$, respectively.

Apply Lemma~\ref{lem:eliminate} at $v$ with $c,d,x,u$ in place of $s,t,a,y$. Since $P_{G-E(R)}=0$, we obtain
$$
          PP_{G-E(R)-v-cd}=0,\qquad P=Q(c,x)-Q(d,x) .
$$
We keep $P$ as a factor throughout the next two deletions. It does not involve $u$, which now has just three neighbours $x,a,b$. Taking the coefficient of $u^3$ gives
$$
                PP_K=0,\qquad K=G-E(R)-\{u,v\}-cd .
$$

\Needspace{10\baselineskip}
In $K$ the neighbours of $b$ are $s,t,a,c$. Let $B=K-b-st$. Since $P$ is independent of $b$, Lemma~\ref{lem:eliminate} applied at $b$ to $PP_K=0$ gives
$$
                  Q(s,a)PP_B=Q(t,a)PP_B .
$$
Neither $s$ nor $t$ is adjacent to $u$ or $v$, so
\begin{equation}\label{eq:oppdegree}
              \min\{d_B(s),d_B(t)\}=\min\{d(s),d(t)\}-2=2 .
\end{equation}
As $P$ contains neither $s$ nor $t$, the degree bound in \eqref{eq:oppdegree} ensures that Lemma~\ref{lem:transfer} applies to $W=PP_B$. Identifying $s$ with $a$ leaves $P$ unchanged, so
$$
                     PP_{B/(s=a)}=0 .
$$

We can now complete the identification postponed at $v$. Substituting the expression for $P$ gives
$$
               Q(c,x)P_{B/(s=a)}=Q(d,x)P_{B/(s=a)} .
$$
The three edges $cv,cd,cb$ have been deleted, leaving $c$ of degree two. A second application of Lemma~\ref{lem:transfer}, now to $P_{B/(s=a)}$ with $c,d,x$ in place of $s,t,a$, yields
$$
                       P_{B/(s=a,\,c=x)}=0 .
$$

\Needspace{11\baselineskip}
It remains to check the two identifications in $J=G-\{u,v,b\}-st-cd$, which is $B$ with the edges of $R$ restored. The paths $abs$ and $xvc$ are disjoint, so we can identify the two pairs separately in the plane.
\begin{enumerate}
\item At $b$ the neighbours $a,t,s$ are consecutive, $at\notin E(G)$ since $ab$ lies in $abu$, and $ts\in E(G)$. A short path from $a$ to $s$ in $J$ would avoid $bs,ts$. By Lemma~\ref{lem:rotation}(ii), such a path would make $b$ low, a contradiction. Thus $\dist_J(a,s)\ge4$.
\item At $v$ the neighbours $x,c$ are nonconsecutive. By Observation \ref{obs:shortpath}, a short path from $x$ to $c$ avoiding $v$ must start with $xu$ or end with $dc$, since the unique triangles on $xv,cv$ are $xvu,cvd$. Thus $\dist_J(x,c)\ge4$.
\item No edge joins $\{a,s\}$ to $\{x,c\}$. Neither $ac$ nor $sc$ is present since $bc$ lies in no triangle. The edge $ax$ would give a second triangle on $ux$. If $sx$ were present, the path $xsb$ would contradict Observation \ref{obs:shortpath} at $u$, since $x,b$ are nonconsecutive there.
\end{enumerate}
The first two checks exclude loops, parallel edges and new triangles involving only one merged vertex. The last excludes any such configuration involving both. This gives a smaller plane graph without adjacent triangles and with the same outer cycle $R$. Deleting $E(R)$ gives $B/(s=a,\,c=x)$, contrary to minimality.
\end{proof}

It follows, by Lemma~\ref{lem:opposite} and symmetry, that if
\(u,v\) are low in Figure~\ref{fig:three}, then
\begin{equation}\label{eq:pair}
                       \rho(b)+\rho(c)\ge2 .
\end{equation}
Indeed, if either term is zero the other is two, and otherwise both
terms are positive.

\begin{lemma}\label{lem:single}
If \(u,v\) are low and \(x\) is high in Figure~\ref{fig:three}, then
\begin{equation}\label{eq:single}
                    \rho(a)+\rho(x)+\rho(d)\ge1 .
\end{equation}
\end{lemma}
\begin{proof}
Suppose \(\rho(a)=\rho(x)=\rho(d)=0\).
Apply Lemma~\ref{lem:side} at \(u\) to the face \(uaix\) across \(ux\)
and at \(v\) to the face \(vdjx\) across \(vx\). This shows that
both \(xi\) and \(xj\) lie in triangles. Since \(d(x)=5\), write \(k\)
for its fifth neighbour; its cyclic order is \(i,u,v,j,k\).
Every triangle at \(x\) is facial by Lemma~\ref{lem:short}, and
\(xu,xv\) already belong to \(T\). Consequently the two triangles
must be \(xik\) and \(xjk\). They share \(xk\), a contradiction.
See Figure~\ref{fig:charge}(b).
\end{proof}
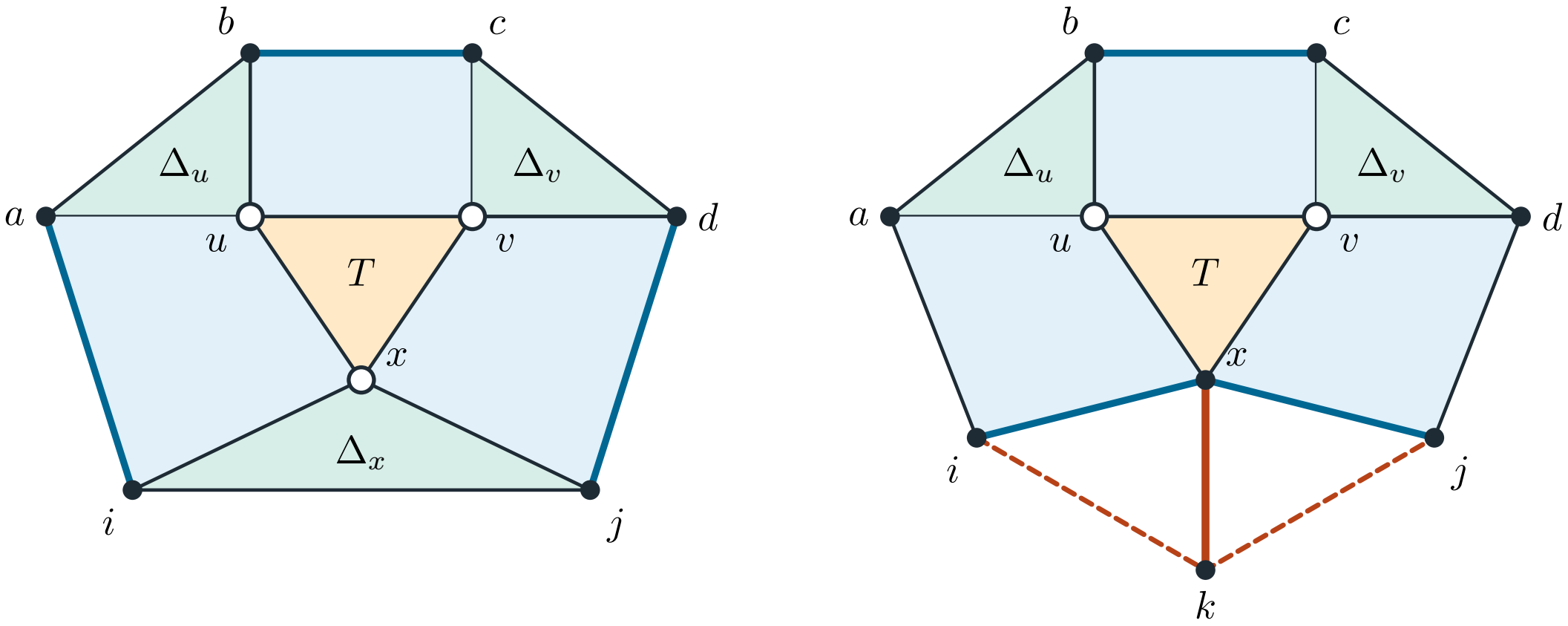
\begin{figure}[htbp]
\centering
\begin{tikzpicture}[scale=.99]
\foreach \shift in {0,7.6}{
 \begin{scope}[xshift=\shift cm]
 \Tpoints
 \ifdim\shift pt=0pt
    \coordinate (i) at (-2.06,-2.46);
    \coordinate (j) at (2.06,-2.46);
    \fill[leaffill] (x)--(i)--(j)--cycle;
    \draw[edge] (i)--(j);
    \Tfull
    \draw[focus] (b)--(c) (a)--(i) (d)--(j);
    \node[letter] at (0,-2.126) {$\Delta_x$};
    \ptat[low]{x}{16}
    \node[panel] at (0,-4.06) {(a) Three low vertices};
 \else
    \Tfull
    \draw[focus] (b)--(c) (i)--(x)--(j);
    \draw[cut] (i)--(k)--(j);
    \draw[clay,line width=2pt] (x)--(k);
    \ptat{x}{23}\ptat{k}{270}
    \node[panel] at (0,-4.06) {(b) Two low vertices};
 \fi
 \Tnames\Tlabels
 \end{scope}}
\end{tikzpicture}
\caption{The configurations used in the two charge cases. In (a) each heavy edge accounts for at least two units. In (b) the two dashed edges would force two triangles sharing $xk$ if $\rho(a)=\rho(x)=\rho(d)=0$.}\label{fig:charge}
\end{figure}

\section{Discharging}\label{sec:discharging}

We now use the structural conclusions of Section~\ref{sec:proof} to derive a contradiction by the discharging method. 

First we define charges for vertices and faces as follows:

For each interior vertex $w$, $\mu(w) = 6(d_G(w)-4)$, and for a root $w$, $\mu(w) = 6(d_G(w)-3)$. Let the outer face bounded by $R$ have charge zero, and for each face $F \ne R$, let 
$\mu(F)=  6(|F|-4)$, where $|F|$ is the length of its boundary walk. 
Let $n=|V(G)|$, $e=|E(G)|$, $r=|V(R)|$ and let $q$ be the number of faces. It follows from Euler's formula that the summation of all the charges of the vertices and faces is
\[
6\bigl(2e-4n+r+2e-r-4(q-1)\bigr)=-24.
\]

Use the values of \(\rho\) defined in Section~\ref{sec:proof}.
We transfer charge by the following rules.
\begin{enumerate}[label=\textup{(R\arabic*)},leftmargin=3em]
\item Each high vertex $w$ sends two units to each internal triangle at $w$ with no low vertex, and $3+\rho(w)$ units to each other internal triangle at $w$.
\item If an edge from a root $w$ to an interior vertex belongs to a triangle, $w$ sends $3+\rho(w)$ units to that triangle along the edge.
\end{enumerate}
Write $\mu'$ for the resulting charge.

\subsubsection*{Vertices}

A low vertex retains charge zero. Let $w$ be high. The triangles at $w$ use disjoint pairs of edges, so $2\tau(w)\le d_G(w)$.

If $\tau(w)\le d_G(w)-4$, then $w$ sends out at most five units to each of its $\tau(w)$ internal triangles. Thus
$$
                      \mu'(w)\ge 6(d_G(w)-4)-5\tau(w)\ge0.
$$

If $\tau(w)>d_G(w)-4$, then $d_G(w)-3\le\tau(w)\le d(w)/2$. Hence $(d_G(w),\tau(w))$ is either $(5,2)$ or $(6,3)$.
\begin{enumerate}
\item Suppose $(d_G(w),\tau(w))=(5,2)$. If $\rho(w)=0$, it sends out $3+3$ units. Otherwise at least one of its two internal triangles has no low vertex, and $w$ sends out at most $2+4$ units. In both cases $\mu'(w)\ge6-6=0$.
\item Suppose $(d_G(w),\tau(w))=(6,3)$. We have $\rho(w)=1$, so $w$ sends out at most four units to each of three triangles. Hence $\mu'(w)\ge12-3\cdot4=0$.
\end{enumerate}

Now let $w$ be a root. Then $\rho(w)=1$ for $d_G(w)\le3$ and $\rho(w)=2$ for $d_G(w)\ge4$. Exactly $d_G(w)-2$ incident edges join $w$ to interior vertices, and each is in at most one triangle. Thus
$$
       \mu'(w)\ge 6(d_G(w)-3)-(3+\rho(w))(d_G(w)-2)
       =
       \begin{cases}
          -6 &\text{if } d_G(w)=2,\\
          -4 &\text{if } d_G(w)=3,\\
          d_G(w)-8 &\text{if } d_G(w)\ge4.
       \end{cases}
$$
Since $G$ is connected and has an interior vertex, at least one root has degree at least three. If $r=5$, all roots have degree at least three by Lemma~\ref{lem:root}. Consequently
$$
       \sum_{w\in V(R)}\mu'(w)\ge
       \begin{cases}
          -6(r-1)-4\ge-22 &\text{if }r\le4,\\
          -4r=-20 &\text{if }r=5.
       \end{cases}
$$

\subsubsection*{Bounded faces}

Since $G$ is simple and connected and contains the cycle $R$, every face has length at least three. Every bounded face of length at least four retains nonnegative charge. Each bounded triangular face $T$ meeting $R$ has either one or two roots, since $R$ is chordless and $G$ has an interior vertex. In either case exactly two edges of $T$ join a root to an interior vertex. By (R2), $\mu'(T)\ge -6+2\cdot4=2$.

If $T$ is internal and has no low vertex, it receives $3\cdot2$ units by (R1). If it has exactly one low vertex, it receives at least $2\cdot3$ units. Only weak triangles may still have negative charge.

For a weak triangle $T$, we consider the total new charge at $T$ and its companion triangles. By Lemma~\ref{lem:three},  each non-weak triangle $T'$ is the companion triangle of at most one weak triangle.  

Let $T$ be a weak triangle as depicted in  Figure~\ref{fig:u}. We have
$$
                    \mu'(\Delta_u)\ge\rho(a)+\rho(b).
$$
There are three cases for $\Delta_u=uab$.
\begin{enumerate}
\item If $a,b$ are high, (R1) gives $\mu'(\Delta_u)=-6+(3+\rho(a))+(3+\rho(b))$.
\item If $a,b$ are roots, (R2) gives the same sum, along $au$ and $bu$.
\item If only $a$ is a root, then $u,b$ are two interior neighbours of $a$. Thus $d(a)\ge4$ and $\rho(a)=2$. By (R2), $a$ sends five units along each of $au,ab$, giving $\mu'(\Delta_u)=4\ge\rho(a)+\rho(b)$. The case in which only $b$ is a root is symmetric.
\end{enumerate}

For a triangle \(T=uvx\) with \(u,v\) low, assign \(\rho(b)\) from
\(\Delta_u\) and \(\rho(c)\) from \(\Delta_v\) to \(uv\), as in
Figure~\ref{fig:three}. These terms sum to at least two by
\eqref{eq:pair}. The other two terms available from these companions
are \(\rho(a)\) and \(\rho(d)\).

\noindent\textit{Case 1. All three vertices of $T$ are low.}
The triangle $T$ receives nothing. The edges opposite $uv,ux,vx$ in the three $4$-faces are $bc,ai,dj$, respectively, as in Figure~\ref{fig:charge}(a). Applying \eqref{eq:pair} to each edge of $T$, we obtain
\[
 \begin{aligned}
       \mu'(T)+\mu'(\Delta_u)+\mu'(\Delta_v)+\mu'(\Delta_x)
          &\ge -6+\big(\rho(b)+\rho(c)\big)\\
          &\quad+\big(\rho(a)+\rho(i)\big)+\big(\rho(d)+\rho(j)\big)\\
          &\ge -6+2+2+2=0 .
 \end{aligned}
\]

\medskip
\noindent\textit{Case 2. The vertex \(x\) is high.}
It sends \(3+\rho(x)\) to \(T\). By \eqref{eq:pair} and
Lemma~\ref{lem:single}, the total charge of the group is at least
\[
  -3+\bigl(\rho(b)+\rho(c)\bigr)
     +\bigl(\rho(a)+\rho(x)+\rho(d)\bigr)
  \ge -3+2+1=0 .
\]

Thus the bounded faces together have nonnegative final charge,
every interior vertex has nonnegative final charge, and the roots
together have at least \(-22\). This contradicts the initial total
of \(-24\), a contradiction. This completes the proof of Theorem~\ref{thm:disc} and hence
Theorem~\ref{thm:main}. \hfill\(\square\)

\medskip
\noindent\textbf{Remark.}
The same argument proves that $P_{G-E(R)}$ is nonzero in the quotient ring with bounds $f_R$ over every field. Work over the given field from the start and choose a minimum counterexample to this assertion. The coefficient identities and identifications use no division, the gluing step multiplies two nonzero scalars, and the structural and charge arguments are unchanged. Consequently, the integer coefficients of the witness monomials have greatest common divisor one. In particular, $P_{G-E(R)}$ has a witness monomial with odd coefficient.

\section*{Declaration of generative AI use }
The proofs in this paper were assisted by GPT-6.3 Astra. We  reviewed and refined the
ideas and proofs provided by AI, and wrote the paper.  The authors take full responsibility for the content of this paper.

\Needspace{30\baselineskip}

\end{document}